\documentclass[11pt,reqno,a4paper]{amsart}
\usepackage[T1]{fontenc}
\usepackage{lmodern,amsmath,amssymb,amsthm,mathtools,microtype}
\usepackage[hmargin=28mm,vmargin=26.5mm]{geometry}
\usepackage[hidelinks]{hyperref}
\hypersetup{pdftitle={Positive sectional curvature on RP2 x S2},
            pdfauthor={Kefeng Liu and Liangdi Zhang}}
\AtBeginDocument{\setlength{\parskip}{3pt plus .5pt minus .5pt}}
\numberwithin{equation}{section}
\newtheorem{proposition}{Proposition}[section]
\newtheorem{theorem}[proposition]{Theorem}
\newtheorem{corollary}[proposition]{Corollary}
\newtheorem{lemma}[proposition]{Lemma}
\newcommand{\RP}{\mathbb{RP}}
\newcommand{\R}{\mathbb R}
\newcommand{\Bcal}{\mathcal B}
\newcommand{\Gr}{\mathrm{Gr}_2}
\DeclareMathOperator{\spanop}{span}

\title[Positive sectional curvature on $\RP^2\times\mathbb{S}^2$]{Positive sectional curvature on $\RP^2\times\mathbb{S}^2$}

\author{Kai Liu}
\address{School of Mathematical Sciences,\newline East China Normal University, Shanghai 200241, China}
\email{lkcreate@126.com}
\author{Kefeng Liu}
\address{Mathematical Sciences Research Center,\newline Chongqing University of
Technology, Chongqing 400054, China}
\email{kefengliu@cqut.edu.cn}
\author{Liangdi Zhang}
\address{Mathematical Sciences Research Center,\newline Chongqing University of
Technology, Chongqing 400054, China}
\email{ldzhang91@163.com}

\date{}
\begin{document}

\begin{abstract}
We construct real-analytic metrics of positive sectional curvature on $\RP^2\times\mathbb{S}^2$ for which both coordinate projections are Riemannian submersions. Each nearby pair of smooth base metrics is realized by a path of positively curved metrics representing uncountably many classes up to diffeomorphism and scale. As a consequence, the only closed connected four-manifolds that split as products of positive-dimensional manifolds and admit positive sectional curvature are $\mathbb{S}^2\times\mathbb{S}^2$ and $\RP^2\times\mathbb{S}^2$.
\end{abstract}
\maketitle

\section{Introduction}

Hopf conjectured that $\mathbb{S}^2\times\mathbb{S}^2$ admits no metric of positive sectional curvature (see Wilking \cite[Conjecture~5.4]{WilkingSurvey}). Brendle and Hung \cite{BH} constructed such a metric by perturbing a Cheeger--M\"uter metric. Fang and Wu \cite{FW} obtained positivity by a second variation.

Cavenaghi, Georgiev and Speran\c ca \cite{CGS}, and Li and Petersen \cite{LP}, constructed positively curved metrics on $\mathbb{S}^2\times\mathbb{S}^2$ for which the first coordinate projection is a Riemannian submersion. Li and Petersen use the inverse metric to preserve this projection. We preserve both coordinate projections with fixed base metrics, as well as the antipodal symmetry on the first sphere, by varying only the mixed block of the inverse metric. Denote the resulting cometric by $Q_{\varepsilon,t}$.

\begin{theorem}\label{thm:sectional}
For $(\varepsilon,t)$ near $(0,0)$, the inverse of $Q_{\varepsilon,t}$ descends to a real-analytic metric $g_{\varepsilon,t}$ on $\RP^2\times\mathbb{S}^2$. Both coordinate projections are Riemannian submersions. Their base metrics are $\bar b_\varepsilon$ on $\RP^2$ and its lift $b_\varepsilon$ on $\mathbb{S}^2$. There exist constants $a,\varepsilon_0>0$ such that
\begin{equation}\label{eq:bound-sec}
 \min\sec(g_{\varepsilon,t})\ge\frac{\varepsilon^2t^2}{322}
 \qquad(0<|\varepsilon|<\varepsilon_0,\quad 0<|t|\le a|\varepsilon|).
\end{equation}
\end{theorem}

The variation combines the tensors of Fang and Wu \cite{FW} with their antipodal pullbacks. Theorem~\ref{thm:sectional} supplies the nonorientable example in the following classification, for which Synge's theorem \cite{Synge} gives the topological restriction.

\begin{corollary}\label{cor:products}
A closed connected four-manifold that is a smooth product of two positive-dimensional closed manifolds admits positive sectional curvature if and only if it is diffeomorphic to $\mathbb{S}^2\times\mathbb{S}^2$ or $\RP^2\times\mathbb{S}^2$.
\end{corollary}

The two products have the same universal cover, $\mathbb{S}^2\times\mathbb{S}^2$, which restricts their isometry groups.

\begin{corollary}\label{cor:symmetry}
Every metric of positive sectional curvature on a closed connected four-manifold that is a smooth product of two positive-dimensional closed manifolds has finite isometry group.
\end{corollary}

\section{Construction and curvature estimate}\label{sec:sectional}

Work on $M=\mathbb{S}^2\times\mathbb{S}^2$. For $p,q\in\mathbb{S}^2\subset\R^3$ and $u\in\R^3$, set
\[
 K_u(p)=u\times p,\qquad
 X_u=(u\times p,0),\quad Y_u=(0,u\times q),\quad V_u=X_u+Y_u.
\]
Here $\times$ is the Euclidean vector product, $K_u$ is the rotation field with axis $u$, and $X_u,Y_u$ are its lifts to the two factors. In $X_q$, the axis is the second point. In an oriented eigenbasis for the anisotropy of Fang and Wu \cite{FW}, set
\[
 \begin{gathered}
 A=\operatorname{diag}(-1,0,1),\qquad B=I+\varepsilon A,\\
 v=(1,1,1),\qquad d=(2,-1,2),\qquad\lambda=1/384.
 \end{gathered}
\]
Write $U\odot V=(U\otimes V+V\otimes U)/2$ and $U^2=U\otimes U$, also for covectors. Let $e_1,e_2,e_3$ be the standard basis, and let $g_{\rm rd}$ and $g_{\rm prod}$ be the unit round metric and its product. Define
\begin{equation}\label{eq:cometrics}
 \begin{aligned}
 Q_\varepsilon&=2\left(g_{\rm prod}^{-1}+\sum_{i,j}B_{ij}V_{e_i}\odot V_{e_j}\right),\\
 b_\varepsilon^{-1}&=2\left(g_{\rm rd}^{-1}+\sum_{i,j}B_{ij}K_{e_i}\odot K_{e_j}\right).
 \end{aligned}
\end{equation}
The metric $b_\varepsilon$ is antipodally invariant. Let $\bar b_\varepsilon$ be its quotient on $\RP^2$. On the double cover, the cometric in Theorem~\ref{thm:sectional} is
\begin{equation}\label{eq:main-cometric}
 Q_{\varepsilon,t}=Q_\varepsilon-4\varepsilon tX_q\odot Y_v
 +4t^2\bigl(\varepsilon^2X_v\odot Y_v-\lambda X_d\odot Y_d\bigr).
\end{equation}
Write $g_\varepsilon=Q_\varepsilon^{-1}$ and $J_u=X_u-Y_u$. Define
\[
 \mathcal V(u)=V_u,\qquad C_B=I+\mathcal V B\mathcal V^*,
\]
where the adjoint uses $g_{\rm prod}$. Then
\[
 g_\varepsilon(Z,U)=\tfrac12g_{\rm prod}(Z,C_B^{-1}U).
\]
For small $|\varepsilon|$, $g_\varepsilon$ is real analytic and invariant under $\tau(p,q)=(-p,q)$. Unless stated otherwise, duals and norms in this section use $g_\varepsilon$.

\subsection{The antipodal variation}
Set $w=p\cdot q$. Fang and Wu \cite[(5)]{FW} use
\begin{equation}\label{eq:variations}
 h_u=V_{p+q}^\flat\odot V_u^\flat-V_{q-p}^\flat\odot J_u^\flat,
 \qquad
 \ell_u=-\frac{3(1-w)^2}{4(2-w)}(V_u^\flat)^2.
\end{equation}
Since $h_u=2V_p^\flat\odot X_u^\flat+2V_q^\flat\odot Y_u^\flat$ and $V_q=X_q$,
\begin{equation}\label{eq:sums}
 h_u+\tau^*h_u=4X_q^\flat\odot Y_u^\flat,
 \qquad
 \ell_u+\tau^*\ell_u=-\frac3{4-w^2}(V_u^\flat)^2.
\end{equation}

A flat flag $F=(p,q,[n])$, where $|n|=1$ and $n\perp p,q$, gives the plane
\[
 \Pi_\varepsilon(F)=C_B\spanop\{(n\times p,0),(0,n\times q)\}.
\]
Fang and Wu \cite[Lemma~1.1]{FW} show that $K_{g_\varepsilon}\ge0$, with zero set precisely these planes. This set is a compact smooth submanifold of $\Gr(TM)$ with positive normal Hessian, including over $p=\pm q$. Each plane is tangent to a totally geodesic flat. For $\varepsilon=0$ these are $T_n=C_n\times C_n$, where $C_n=\mathbb{S}^2\cap n^\perp$.

For $g+sh+s^2\ell$, let $\Phi(z,s)$ be the sectional curvature on a transverse disk centered at a flat plane of $g=g_\varepsilon$. If $\delta K_g[h]=0$ on the flat planes, the coefficient of $s^2$ in $\min_z\Phi(z,s)$ is independent of the disk \cite[(3)]{FW}:
\begin{equation}\label{eq:hessian}
 \Bcal_g(h,\ell)
 =\tfrac12\bigl(\Phi_{ss}-\Phi_{sz}\Phi_{zz}^{-1}\Phi_{zs}\bigr)_{(0,0)}
 =\Bcal_g(h,0)+\delta K_g[\ell].
\end{equation}
The first term is quadratic in $h$. On each flat, $h_u$ vanishes on pairs of tangent vectors by \cite[(6)]{FW}. The same holds for $\tau^*h_u$ since $\tau$ preserves the flat set. The linearized Gauss equation gives zero first variation. Fang and Wu \cite[Proposition~2.1]{FW} compute
\begin{equation}\label{eq:fw}
 \Bcal_{g_0}(h_u,\ell_u)=\beta(w)(u\cdot n)^2,
 \qquad \beta(w)=\frac{11-w}{24(4+w)}.
\end{equation}

\begin{proposition}\label{prop:cross}
For every flat flag of $g_0$ and all $u,u'\in\R^3$,
\[
 \Bcal_{g_0}(h_u+\tau^*h_{u'},\ell_u+\tau^*\ell_{u'})
 =\beta(w)(u\cdot n)^2+\beta(-w)(u'\cdot n)^2.
\]
\end{proposition}
\begin{proof}
Let $P_F$ polarize $h\mapsto\Bcal_{g_0}(h,0)$. First suppose $p\ne\pm q$. Then $[n]=[p\times q]$, and the Grassmann fiber is transverse to the flat set. Use graph coordinates $z:\Pi_0(F)\to\Pi_0(F)^\perp$.

The diagonal isometry $D_U(p,q)=(Up,Uq)$, $U\in O(3)$, commutes with $\tau$ and satisfies $D_U^*h_u=h_{U^{-1}u}$. Reflection in $n^\perp$ makes $h_u,\tau^*h_u$ even for $u\perp n$ and odd for $u\parallel n$. Invariance of $P_F$ eliminates the even--odd pairings.

For a linear combination $h$ of even tensors, $T_n$ remains a fixed, totally geodesic flat torus for $g_0+sh$. Reflection acts by $z\mapsto-z$, so
\[
 \Phi(0,s)=0,\qquad \Phi(z,s)=\Phi(-z,s),\qquad
 \Phi_{ss}(0,0)=\Phi_{zs}(0,0)=0.
\]
Equation~\eqref{eq:hessian} and polarization eliminate the even--even pairings.

For the odd--odd pairing, take $u=u'=n$. Let $S$ interchange the factors, $\iota(p,q)=(-p,-q)$, and $R$ be the half-turn about $\R(p+q)$. Then $D_RS$ fixes $F$ and $Rn=-n$. Since $S^*h_n=h_n$, $\iota^*h_n=-h_n$ and $S\tau S=\iota\tau$, we have
\[
 (D_RS)^*h_n=-h_n,\qquad
 (D_RS)^*(\tau^*h_n)=\tau^*h_n.
\]
Invariance of $P_F$ now gives
\[
 P_F(h_n,\tau^*h_n)=-P_F(h_n,\tau^*h_n)=0.
\]
At $p=\pm q$ the flat planes vary with $[n]$ in the Grassmann fiber. The Hessian in \eqref{eq:hessian} is positive on disks transverse to the flat set in the full Grassmann bundle. Regular pairs in $n^\perp$ approach $(p,q)$ with $[n]$ fixed, so the cancellation extends by continuity. Apply \eqref{eq:fw} at $F$ and $\tau F$.
\end{proof}

Let $h^+,\ell^+$ denote the sums in \eqref{eq:sums} for $u=v$. The analytic, $\tau$-invariant comparison metric
\begin{equation}\label{eq:metric}
 G_{\varepsilon,t}=g_\varepsilon+\varepsilon th^+
       +t^2\bigl(\varepsilon^2\ell^+-\lambda(J_d^\flat)^2\bigr)
\end{equation}
descends to a metric $\bar G_{\varepsilon,t}$ on $\RP^2\times\mathbb{S}^2$ for small parameters.

\begin{lemma}\label{lem:minimum}
On smoothly varying normal disks at the flat flags, the sectional curvature minima of $G_{\varepsilon,t}$ satisfy
\[
 m_G(F,\varepsilon,t)=\varepsilon^2t^2\kappa(F)
       +O(|\varepsilon|^3t^2+|\varepsilon|\,|t|^3+t^4),
 \qquad \kappa(F)\ge\frac{13}{4176},
\]
uniformly on the compact flag set.
\end{lemma}
\begin{proof}
Put $\chi=v\cdot n$, $\psi=d\cdot n$, $W(n)=(An)\times n$ and $H=W(W(\psi^2))$. Write $\xi,\eta$ for the parallel orthogonal frame of Fang and Wu \cite[Lemma~1.2 and (6)]{FW}. Then
\[
 \begin{gathered}
 |\xi|^2=L_\varepsilon=1+2\langle Bn,n\rangle,\quad |\eta|^2=1,\quad \xi n=2\varepsilon W(n),\\
 J_d^\flat(\xi)=0,\qquad J_d^\flat(\eta)=-\psi.
 \end{gathered}
\]
Here $n$ is chosen locally on each flat. The linearized Gauss equation \cite[(4)]{FW} gives
\[
 \delta K_{g_\varepsilon}[-(J_d^\flat)^2]
 =\frac{\xi^2(\psi^2)}{2L_\varepsilon}
 =\frac{2\varepsilon^2H}{L_\varepsilon}.
\]

Transport the normal disks by $C_BC_I^{-1}$. The positive normal Hessian makes $m_G$ smooth. Write $[t^j]$ for the Taylor coefficient at $t=0$. The constant and linear terms vanish, and \eqref{eq:hessian} gives
\[
 [t^2]m_G=\varepsilon^2\left(\Bcal_{g_\varepsilon}(h^+,\ell^+)
                    +\frac{2\lambda H}{L_\varepsilon}\right).
\]
Since $L_\varepsilon=3+O(|\varepsilon|)$, Proposition~\ref{prop:cross} yields
\begin{equation}\label{eq:expansion}
 \begin{aligned}
 [t^2]m_G&=\varepsilon^2\bigl(\kappa(F)+O(|\varepsilon|)\bigr),\\
 \kappa(F)&=\frac{44+w^2}{12(16-w^2)}\chi^2+\frac{H}{576}.
 \end{aligned}
\end{equation}
Also $G_{0,t}=G_{0,-t}$, so $[t^3]m_G=O(|\varepsilon|)$. Taylor's formula gives the stated uniform remainder.

Put $x=|\chi|$ and $\sigma=\psi-\chi$. Bessel's inequality for $v\perp(d-v)$ gives $2x^2+\sigma^2\le6$. Direct calculation yields
\[
 W\psi=1-\chi^2,\qquad 3W\chi=\sigma^2+x^2-3+\chi\sigma .
\]
Since $|\sigma^2+x^2-3|\le3-x^2$,
\[
 3|\psi W\chi|\le(\sqrt6+x)(3-x^2+\sqrt6\,x)
 =3\sqrt6+9x-x^3 .
\]
Using $H=2(1-\chi^2)^2-4\psi\chi W\chi$ and $\beta(w)+\beta(-w)\ge11/48$, we get
\[
 576\kappa(F)\ge 2+116x^2-4\sqrt6\,x
 =116\left(x-\frac{\sqrt6}{58}\right)^2+\frac{52}{29}. \qedhere
\]
\end{proof}

For each $n$, the coefficient of $\chi^2$ in \eqref{eq:expansion} is smallest at $w=0$, attained by taking $p\perp q$ in $n^\perp$. Curvature stays uniformly positive off a tubular neighborhood of the flat set. Thus Lemma~\ref{lem:minimum} gives
\[
 \lim_{\substack{\varepsilon\to0\\0<|t|=o(|\varepsilon|)}}
 \frac{\min\sec(\bar G_{\varepsilon,t})}{\varepsilon^2t^2}
 =\min_{|n|=1}\left(\frac{11}{48}\chi^2+\frac{H}{576}\right).
\]
In particular, $\min\sec(\bar G_{r^2,r^3})\ge r^{10}/322$ for all sufficiently small $r>0$.

\subsection{Keeping both base metrics fixed}

Put $Z_1=X_q$, $Z_2=Y_v$ and $Z_3=X_v$. Expanding the inverse of \eqref{eq:main-cometric} gives
\begin{equation}\label{eq:difference}
 Q_{\varepsilon,t}^{-1}-G_{\varepsilon,t}
 =t^2\bigl(\lambda(V_d^\flat)^2+\varepsilon^2E_\varepsilon^\flat\bigr)+O(t^3),
\end{equation}
where both indices of $E_\varepsilon$ are lowered and
\begin{equation}\label{eq:error-tensor}
 \begin{aligned}
 E_\varepsilon={}&4\bigl(|Z_2|^2Z_1^2+|Z_1|^2Z_2^2
                   +2\langle Z_1,Z_2\rangle Z_1\odot Z_2\bigr)\\
 &+\frac3{4-w^2}(Z_3+Z_2)^2-4Z_3\odot Z_2.
 \end{aligned}
\end{equation}
The identity $J_d^2+4X_d\odot Y_d=V_d^2$ gives the first term in \eqref{eq:difference}. By smooth inversion on the compact cover, the remainder is $O(t^3)$ in $C^2(M)$ uniformly for small $|\varepsilon|$.

\begin{lemma}\label{lem:zero-variation}
On every flat flag,
\[
 \delta K_{g_\varepsilon}[(V_d^\flat)^2]=0,
 \qquad \delta K_{g_0}[E_0^\flat]=0.
\]
\end{lemma}
\begin{proof}
For a parallel frame $\xi,\eta$ on a totally geodesic flat,
\begin{equation}\label{eq:gauss-linear}
 |\xi\wedge\eta|^2\delta K_g[h]
 =\xi\eta h(\xi,\eta)-\tfrac12\eta^2h(\xi,\xi)
                         -\tfrac12\xi^2h(\eta,\eta).
\end{equation}
Set $r_1=n\times p$, $r_2=n\times q$. Fang and Wu \cite[Lemma~1.2]{FW} give the parallel frame
\[
 \xi=C_B(r_1,r_2),\qquad \eta=C_B(-r_1,r_2),\qquad \eta n=0.
\]
Since $g_\varepsilon(Z,C_BZ')=\tfrac12g_{\rm prod}(Z,Z')$,
\[
 V_d^\flat(\xi)=d\cdot n,\qquad V_d^\flat(\eta)=0.
\]
Substitution in \eqref{eq:gauss-linear} proves the first identity.

For $\varepsilon=0$, take equally oriented angles $s,r$ on $C_n^2$, with the same origin. Then $w=\cos(s-r)$. The orthogonal tangent and normal blocks of $g_0$, in the bases $((r_1,0),(0,r_2))$ and $((n,0),(0,n))$, are
\[
 \frac16\begin{pmatrix}2&-1\\-1&2\end{pmatrix},
 \qquad \frac1{2(4-w^2)}\begin{pmatrix}2&-w\\-w&2\end{pmatrix}.
\]
With $D_0=\partial_s+\partial_r$ and $\chi=v\cdot n$,
\[
 Z_1^\flat|_{TC_n^2}=0,\quad |Z_1|^2=\frac{1-w^2}{4-w^2},\quad
 Z_2^\flat(D_0)=Z_3^\flat(D_0)=\frac\chi6.
\]
The tangential coefficients of $Z_2^\flat,Z_3^\flat$ are constant. Thus $h=E_0^\flat|_{TC_n^2}$ depends only on $s-r$, and
\[
 h(D_0,D_0)
 =\left(\frac{4(1-w^2)+12}{4-w^2}-4\right)\frac{\chi^2}{36}=0.
\]
Equation~\eqref{eq:gauss-linear}, with primes denoting $s-r$ derivatives, now reads
\[
 |\partial_s\wedge\partial_r|^2\delta K_{g_0}[E_0^\flat]
 =-\tfrac12\bigl(h(D_0,D_0)\bigr)''=0.
\]
The calculation includes $p=\pm q$.
\end{proof}

\begin{proof}[Proof of Theorem~\ref{thm:sectional}]
For small parameters, \eqref{eq:main-cometric} is positive definite, real analytic and $\tau$-invariant. Its inverse descends, and its diagonal cometric blocks $\bar b_\varepsilon^{-1},b_\varepsilon^{-1}$ give the two prescribed Riemannian submersions.

Let $m_g$ denote the curvature minima on the same disks as $m_G$. The two families have the same first $t$-derivative, so the Schur complement terms in \eqref{eq:hessian} cancel. By \eqref{eq:difference} and Lemma~\ref{lem:zero-variation},
\[
 [t^2](m_g-m_G)
 =\lambda\delta K_{g_\varepsilon}[(V_d^\flat)^2]
  +\varepsilon^2\delta K_{g_\varepsilon}[E_\varepsilon^\flat]
 =O(|\varepsilon|^3).
\]
Evenness in $t$ at $\varepsilon=0$ gives $[t^3](m_g-m_G)=O(|\varepsilon|)$. Hence, for $m=m_g$ or $m_G$, Lemma~\ref{lem:minimum} gives uniformly in $F$
\[
 \left|\frac{m}{\varepsilon^2t^2}-\kappa(F)\right|
 \le C\left(|\varepsilon|+\frac{|t|}{|\varepsilon|}+\frac{t^2}{\varepsilon^2}\right)
 \qquad(\varepsilon t\ne0).
\]
The disks cover a fixed neighborhood of the flat set, and curvature stays uniformly positive on its complement. For $0<|t|=o(|\varepsilon|)$ the limit following Lemma~\ref{lem:minimum} thus holds for $g_{\varepsilon,t}$ as well.

Choose $a>0$ and then $\varepsilon_0>0$ so that
\[
 C(\varepsilon_0+a+a^2)\le\frac{13}{4176}-\frac1{322}.
\]
Since $\kappa(F)\ge13/4176$, this gives \eqref{eq:bound-sec} on the disks and, after shrinking $\varepsilon_0$, on their complement.
\end{proof}

\begin{proof}[Proof of Corollary~\ref{cor:products}]
Synge's theorem \cite{Synge}, applied to the manifold or its orientation double cover, gives $|\pi_1(M)|\le2$. A product decomposition has no circle factor, so both factors are closed surfaces with finite fundamental group. Each is $\mathbb{S}^2$ or $\RP^2$, and at most one is $\RP^2$. Theorem~\ref{thm:sectional} and its lift give both possibilities.
\end{proof}

\begin{proof}[Proof of Corollary~\ref{cor:symmetry}]
By Corollary~\ref{cor:products}, the universal cover is $\mathbb{S}^2\times\mathbb{S}^2$. A nonzero Killing field would lift to a nonzero Killing field on the positively curved cover, contrary to Hsiang and Kleiner \cite[Corollary~2]{HK}. The isometry group is a compact Lie group \cite{MyersSteenrod} with zero Lie algebra, hence finite.
\end{proof}

\subsection{The coordinate projections}

\begin{corollary}\label{cor:fixed-bases}
Fix $0<|\varepsilon|<\varepsilon_0$. For every smooth pair of base metrics sufficiently $C^2$-close to $(\bar b_\varepsilon,b_\varepsilon)$, there is a path of positively curved metrics making both coordinate projections Riemannian submersions onto these bases. The path represents uncountably many classes up to diffeomorphism and scale.
\end{corollary}

\begin{proof}
By \eqref{eq:main-cometric}, the antipodal map on the second factor pulls $g_{\varepsilon,t}$ back to $g_{\varepsilon,-t}$. Take $t>0$ and write $\rho(g)=K_{\min}(g)/K_{\max}(g)$. The background $g_\varepsilon$ has both flat and positively curved planes, so
\[
 \rho(g_{\varepsilon,t})>0\quad(0<t\le a|\varepsilon|),\qquad
 \lim_{t\downarrow0}\rho(g_{\varepsilon,t})=0.
\]
Choose $0<t_1<t_2\le a|\varepsilon|$ with distinct endpoint ratios. On $[t_1,t_2]$ replace the diagonal cometric blocks by the prescribed base cometrics. By compactness, small $C^2$ changes preserve positive definiteness, positive curvature and the strict endpoint inequality. Along this path $\rho$ fills an interval. Its invariance under diffeomorphism and scaling distinguishes uncountably many classes in one path component.
\end{proof}

For each positively curved metric in Theorem~\ref{thm:sectional}, each coordinate projection has a fiber that fails to be totally geodesic.

\begin{proposition}\label{con:prop:conformal-obstruction}
Let $(M,g)$ be a closed Riemannian manifold admitting a Riemannian submersion onto a surface with totally geodesic fibers of dimension at least two. Every metric conformal to $g$ has a plane of nonpositive sectional curvature.
\end{proposition}

\begin{proof}
Write a conformal metric as $u^2g$, with $u>0$. At a minimum of $u$, fix a horizontal unit vector $X$. O'Neill's tensor $A_X$ maps the vertical space into the horizontal line perpendicular to $X$. Since the fibers have dimension at least two, its kernel contains a unit vertical vector $U$. O'Neill's formula \cite{ONeill} and $du=0$ give
\[
 \begin{aligned}
 K_g(X,U)&=|A_XU|^2=0,\\
 K_{u^2g}(X,U)&=-u^{-3}\bigl(\operatorname{Hess}u(X,X)
                         +\operatorname{Hess}u(U,U)\bigr)\le0.
 \end{aligned} \qedhere
\]
\end{proof}

For round-fiber connection metrics on $\mathbb{S}^2$- and $\RP^2$-bundles over closed surfaces, constant-radius fibers are totally geodesic. If the radius $r>0$ varies over the base $(\Sigma,h)$, rescaling by $r^{-2}$ gives unit fibers over $(\Sigma,r^{-2}h)$, so Proposition~\ref{con:prop:conformal-obstruction} still applies.

\section*{Funding}
\begingroup
\emergencystretch=4em
Kefeng Liu is partially supported by the National Key Research and
Development Program of China (grant~2024YFA1013201), the Natural Science
Foundation of Chongqing (grant~CSTB2024NSCQ-LZX0040), and the Special
Project of Chongqing Municipal Science and Technology Bureau
(grant~2025CCZ015).

Liangdi Zhang is supported by the National Natural Science Foundation
of China (grant~12601080), the General Program of the Natural Science
Foundation of Chongqing (grant~CSTB2026NSCQ-GPX1340), the Scientific
Research Foundation of Chongqing University of Technology
(grant~2026ZDZ012), the Youth Project of the Science and Technology
Research Program of Chongqing Education Commission of China
(grant~KJQN202601108) and the Chongqing Natural Science Foundation
Innovation and Development Joint Fund (grant~CSTB2025NSCQ-LZX0059).
\par\endgroup

\section*{Declaration of AI use}
ChatGPT was used for preliminary proof development, numerical
experiments, and proofreading. Anthropic's Claude Opus was used for
language editing. The authors take full responsibility for the
content of this article.

\end{document}